\documentclass[11pt]{article}

\usepackage[utf8]{inputenc}
\usepackage[english]{babel}
\usepackage{enumerate}
\usepackage{amsthm,amsmath}
\usepackage{amssymb}
\usepackage{aliascnt} %para que funcione bien \Cref
\usepackage{tikz}

\usepackage[bookmarks]{hyperref}
\hypersetup{
	pdftitle={Induced 4-cycles in realization graphs},
	pdfauthor={Victor N. Schvollner},
	colorlinks=true, linkcolor=blue, citecolor=red,
	filecolor=cyan, urlcolor=magenta
}

\usepackage{cleveref}

\numberwithin{equation}{section}
\newaliascnt{theorem}{equation}%para que funcione bien \Cref
\newtheorem{theorem}[theorem]{Theorem}
\aliascntresetthe{theorem}%para que funcione bien \Cref

\tikzset{v/.style={circle,draw,thin,fill=white,inner sep=2pt},
	lab/.style={font=\footnotesize},
	non/.style={densely dashed}, dia/.style={dotted,thick}}

\newaliascnt{corollary}{theorem}%para que funcione bien \Cref
\newtheorem{corollary}[corollary]{Corollary}
\aliascntresetthe{corollary}%para que funcione bien \Cref

\newaliascnt{lemma}{theorem}%para que funcione bien \Cref
\newtheorem{lemma}[lemma]{Lemma}
\aliascntresetthe{lemma}%para que funcione bien \Cref

\newaliascnt{proposition}{theorem}%para que funcione bien \Cref
\newtheorem{proposition}[proposition]{Proposition}
\aliascntresetthe{proposition}%para que funcione bien \Cref

\crefname{lemma}{Lemma}{Lemmas}
\crefname{proposition}{Proposition}{Propositions}
\crefname{corollary}{Corollary}{Corollaries}
\crefname{theorem}{Theorem}{Theorems}
\crefname{figure}{Figure}{Figures}

\theoremstyle{remark}
\newaliascnt{remark}{theorem}
\newtheorem{remark}[remark]{Remark}
\aliascntresetthe{remark}
\crefname{remark}{Remark}{Remarks}

\theoremstyle{plain}
\newaliascnt{question}{theorem}
\newtheorem{question}[question]{Question}
\aliascntresetthe{question}
\crefname{question}{Question}{Questions}

\title{Induced $4$-cycles in realization graphs}

\author{Victor N. Schv\"ollner\thanks{%
		Instituto de Matem\'atica Aplicada San Luis (IMASL), UNSL--CONICET,
		San Luis, Argentina. \texttt{vnsi9m6@gmail.com}.
}}
\date{}

\begin{document}
	\maketitle

\begin{abstract}
	The realization graph $\mathcal{G}(d)$ of a degree sequence $d$ has the
	labeled realizations of $d$ as vertices, two of them being adjacent when
	they differ by a 2-switch. We prove that the common neighbors of two
	vertices at distance $2$ in a realization graph induce $2K_1$, $3K_1$,
	$4K_1$, $P_3$, $K_{1,3}$ or $C_4$. It follows that a realization graph
	has an induced $4$-cycle unless it is complete, which answers a question
	of Barrus for every class of graphs without induced $4$-cycles; in
	particular, a realization graph is chordal, split or threshold only when
	it is complete. It also follows that a non-complete realization graph has
	at most one universal vertex, and that there are exactly nine planar
	realization graphs. As a consequence, a non-complete interchange graph of
	a class of $(0,1)$-matrices with prescribed row and column sums has an
	induced $4$-cycle and, if its radius is $1$, exactly one central vertex.


\end{abstract}

%=====================================================================
\section{Introduction}\label{sec_intro}

Let $d$ be a degree sequence. A \emph{2-switch} on a realization of $d$
replaces two edges $ab$ and $xy$, such that $bx$ and $ya$ are non-edges, by
the edges $bx$ and $ya$; it preserves the degree sequence. The
\emph{realization graph} $\mathcal{G}(d)$ has the labeled realizations of
$d$ as vertices, two of them being adjacent if one is obtained from the
other by a 2-switch. It is connected \cite{fulkerson1965}, and it has been
studied from several points of view. The \emph{interchange graphs} $G(R,S)$
of the classes of $(0,1)$-matrices with row sum vector $R$ and column sum
vector $S$, introduced by Brualdi \cite{brualdi1980matrices}, are
realization graphs of degree sequences of split graphs
\cite{arikati1999realization}; their diameter, connectivity, Hamiltonicity
and Cartesian primality have been investigated extensively; see
\cite[Chapter~6]{brualdi2006combinatorial} and the references therein. For
arbitrary degree sequences, Barrus \cite{barrus2016realization} showed
that $\mathcal{G}(d)$ is the Cartesian product of the realization graphs of
the components of the canonical decomposition of $d$ due to Tyshkevich
\cite{tyshkevich2000decomposition}, and characterized the degree sequences
whose realization graphs are bipartite, triangle-free, or hypercubes;
Barrus and Haronian \cite{barrus2023cliques} described the cliques of
$\mathcal{G}(d)$ and, in particular, the degree sequences whose realization
graphs are complete. Very recently, it was proved that every realization
graph has a Hamilton path from any prescribed vertex
\cite{hladik2026hamilton}, and that every realization graph and every
interchange graph is Hamilton-laceable or Hamilton-connected
\cite{baggett2026maximal,baggett2026interchange}. The degree of a
realization $X$ in $\mathcal{G}(d)$ is its \emph{2-switch-degree}
\cite{pastine20252}, and the realization graphs having a vertex of
2-switch-degree at most $4$ were determined in
\cite{schvollner2026classification}.

\medskip
\noindent\textbf{Vertices at distance two.} Our main result describes the
common neighbors of two vertices at distance $2$ in a realization
graph: \emph{they induce one of the graphs $2K_1$, $3K_1$, $4K_1$, $P_3$,
$K_{1,3}$ and $C_4$} (\Cref{intervalos}). The idea is simple. If $X$ and $Z$
are at distance $2$, then the symmetric difference
$D=E(X)\,\triangle\,E(Z)$ is the union of two disjoint alternating
$4$-cycles, or a $6$-cycle, or a pair of triangles with a common vertex, and
the common neighbors of $X$ and $Z$ can be read off from $D$. This is an
analogue of the interval condition of Maurer \cite{maurer1973matroid} for
the basis graphs of matroids, where only $2K_1$, $P_3$ and $C_4$ occur.

\medskip
\noindent\textbf{Which graphs are realization graphs?} Brualdi listed the
characterization of the graphs isomorphic to interchange graphs among the
questions on $G(R,S)$ \cite[p.~178]{brualdi1980matrices}, and Barrus
\cite{barrus2016realization} asked for results like his characterization
of triangle-free realization graphs for other classes of graphs, such as
planar or perfect graphs. \Cref{intervalos} answers this question for every
class of graphs without induced $4$-cycles: \emph{a realization graph has
an induced $C_4$ unless it is complete} (\Cref{C4.iff.complete}). Hence a
realization graph is chordal, split or threshold if and only if it is
complete (\Cref{split.iff.complete}); the complete realization graphs, in
turn, are described in \cite[Theorem~4.4]{barrus2023cliques} when they have
at least four vertices, and in
\cite[Theorem~7.7 and Corollary~7.8]{schvollner2026classification} when they
have two or three. We also determine the planar realization graphs: \emph{there are
exactly nine of them}, and only $K_1$, $K_2$, $K_3$ and $C_4$ are
outerplanar (\Cref{planar}).

\medskip
\noindent\textbf{Universal vertices and interchange graphs.} Another
consequence of \Cref{intervalos} is that \emph{a non-complete realization
graph has at most one universal vertex} (\Cref{unique.universal}). Through
the correspondence with interchange graphs, these results give that
$G(R,S)$ has an induced $C_4$ unless it is complete, and that a non-complete
interchange graph of radius $1$ has exactly one central vertex
(\Cref{interchange}). This bears on Brualdi's problem of investigating the
radius and the central vertices of $G(R,S)$
\cite[p.~176]{brualdi1980matrices}, where the case $R=S=(2^{(2)},1)$, with
a unique central vertex, is given as an example.

\medskip
\noindent\textbf{Organization.} \Cref{sec_prelim} contains definitions and
basic facts. \Cref{sec_dos} contains the main theorem and its first
consequences, \Cref{sec_universal} deals with universal vertices and
interchange graphs, and \Cref{sec_planar} with planar realization graphs.
\Cref{sec_open} collects remarks and open questions.

%=====================================================================
\section{Preliminaries}\label{sec_prelim}

Let $G$ be a graph. We write $V(G)$ and $E(G)$ for its vertex set and its
edge set, and $|G|=|V(G)|$ for its order. We write $H\prec G$ to mean that
$H$ is isomorphic to an induced subgraph of $G$, and $G\approx H$ to mean
that $G$ and $H$ are isomorphic. For $n\in\mathbb{N}$ we put
$[n]=\{1,\dots,n\}$; $\dot\cup$ denotes disjoint union, and $A-B$ and
$A\,\triangle\,B$ denote the difference and the symmetric difference of the
sets $A$ and $B$. We write $N_v$ and $\deg_G(v)$ for the neighborhood and
the degree of $v\in V(G)$, and we say that $v$ is \emph{universal} if it is
adjacent to all the other vertices. If $V(G)=[n]$, the degree sequence of
$G$ is $d(G)=(\deg_G(1),\dots,\deg_G(n))$; in a sequence, $a^{(m)}$ stands
for $m$ consecutive entries equal to $a$. As usual, $P_n$, $C_n$ and $K_n$
are the path, the cycle and the complete graph on $n$ vertices,
$K_{n_1,\dots,n_k}$ is the complete multipartite graph with parts of sizes
$n_1,\dots,n_k$, and $mG$ is the disjoint union of $m$ copies of $G$. For
concepts not defined here, such as planar and outerplanar graphs, we refer
the reader to \cite{chartrand2010graphs}.

The \emph{Cartesian product} $A\,\square\,B$ of graphs $A$ and $B$ has
vertex set $V(A)\times V(B)$, and $(a,b)(a',b')$ is an edge if either
$a=a'$ and $bb'\in E(B)$, or $b=b'$ and $aa'\in E(A)$. It is commutative and
associative up to isomorphism, and $A^{\square k}$ denotes the product of
$k$ copies of $A$.

A \emph{pair} of $G$ is a $2$-subset $\{u,v\}$ of $V(G)$, written $uv$;
it is either an edge or a non-edge of $G$, and we call this its
\emph{status} in $G$. We also regard a set of pairs as the edge set of a
graph, and we speak accordingly of the paths and cycles contained in it. Let
$a,b,x,y$ be distinct vertices of $G$ such that $ab,xy\in E(G)$ and
$bx,ya\notin E(G)$. The set of pairs $\tau=\{ab,bx,xy,ya\}$ is called an
\emph{alternating $4$-cycle} of $G$, or \emph{a$4$-cycle} for short, and we
put $V(\tau)=\{a,b,x,y\}$. So the a$4$-cycles of $G$ are the $4$-cycles
whose pairs are alternately edges and non-edges of $G$. The \emph{2-switch}
$\tau$ on $G$ replaces the two edges of $G$ in $\tau$ by the two non-edges.
Thus the 2-switches on $G$ are its a$4$-cycles, and
\begin{equation}
	\label{switch.sim}
	E(\tau(G))=E(G)\,\triangle\,\tau .
\end{equation}
In particular, distinct 2-switches on $G$ produce distinct graphs. If
$\theta$ is a 2-switch on $\tau(G)$, we write $\theta\tau(G)$ for
$\theta(\tau(G))$.

If $\tau$ is as above, then $a,b,x,y$ induce $2K_2$, $P_4$ or $C_4$ in $G$
according as none, one or both of $ax,by$ are edges of $G$. Conversely,
$P_4$ has exactly one a$4$-cycle, whereas $2K_2$ and $C_4$ have exactly two
each, which share the two edges of $2K_2$ and the two non-edges of $C_4$,
respectively. So two distinct a$4$-cycles of $G$ with the same vertices
always share two pairs. A graph is \emph{threshold} if it has no induced
subgraph isomorphic to $2K_2$, $C_4$ or $P_4$
\cite{chvatal1977aggregation,mahadev1995threshold}. Thus $G$ is threshold if
and only if no 2-switch can be performed on $G$. A graph $G$ is \emph{split}
if $V(G)=K\,\dot\cup\,I$, where $K$ is a clique and $I$ is an independent
set of $G$; equivalently, $G$ has no induced subgraph isomorphic to $2K_2$,
$C_4$ or $C_5$ \cite{foldes1977split}. Every threshold graph is split.

Following Tyshkevich \cite{tyshkevich2000decomposition}, let $S$ be a split
graph with a fixed partition $V(S)=K\,\dot\cup\,I$ into a clique and an
independent set, and let $G$ be a graph. The \emph{composition}
$(S,K,I)\circ G$, or simply $S\circ G$, is obtained from the disjoint union
of $S$ and $G$ by adding all the edges between $K$ and $V(G)$. A graph is
\emph{decomposable} if it can be written as $(S,K,I)\circ G$ with
$|S|\geq1$ and $|G|\geq1$, and \emph{indecomposable} otherwise. Every graph
is a composition of indecomposable graphs, its \emph{canonical components},
whose degree sequences are determined by the degree sequence of the graph
\cite{tyshkevich2000decomposition}; in particular, whether a graph is
indecomposable depends only on its degree sequence. A graph is \emph{prime}
if it is indecomposable and has at least two vertices, and a degree sequence
is \emph{prime} if its realizations are prime.

Given a degree sequence $d=(d_1,\dots,d_n)$, a \emph{realization} of $d$ is
a graph $X$ with $V(X)=[n]$ and $d(X)=d$. The \emph{realization graph}
$\mathcal{G}(d)$ is the graph whose vertices are the realizations of $d$,
two of them $X,Y$ being adjacent, written $X\sim Y$, if $Y=\tau(X)$ for
some 2-switch $\tau$ on $X$. Inside other parentheses we omit the
parentheses of a sequence, writing for instance
$\mathcal{G}(2^{(2)},1^{(2)})$ instead of $\mathcal{G}((2,2,1,1))$. Any two
realizations of $d$ are related by a finite sequence of 2-switches
\cite{fulkerson1965,chartrand2010graphs}, so $\mathcal{G}(d)$ is connected.
If $X$ is a graph, we also write $\mathcal{G}(X)$ for $\mathcal{G}(d(X))$,
having labeled $V(X)$ by $[|X|]$; up to isomorphism, the labeling is
irrelevant. The \emph{2-switch-degree} $\deg(X)$ of $X$ is the number of
2-switches that can be performed on $X$ \cite{pastine20252}; since distinct
2-switches on $X$ produce distinct graphs, it is the degree of $X$ as a
vertex of $\mathcal{G}(X)$. As $\mathcal{G}(X)$ is connected,
\begin{equation}
	\label{G(X)=K1}
	\mathcal{G}(X)\approx K_1\iff \deg(X)=0\iff X\text{ is threshold}.
\end{equation}

\begin{lemma}
	\label{dif.sim}
	Let $X$ and $Y$ be realizations of the same degree sequence, and put
	$D=E(X)\triangle E(Y)$.
	\begin{enumerate}[1.]
		\item If $X\neq Y$, then $|D|\geq 4$, with equality if and only if
		$X\sim Y$.
		\item If $\tau$ and $\tau'$ are distinct 2-switches on $X$, then
		$|\tau\cap\tau'|\leq2$, with equality if and only if
		$\tau(X)\sim\tau'(X)$.
	\end{enumerate}
\end{lemma}

\begin{proof}
	(1). Put $D^+=E(X)-E(Y)$ and $D^-=E(Y)-E(X)$. Since
	$\deg_X(v)=\deg_Y(v)$, every vertex $v$ lies in as many pairs of $D^+$ as
	of $D^-$; in particular $|D^+|=|D^-|$, and $D^+\neq\varnothing$ because
	$X\neq Y$. If $D^+=\{uv\}$, then the only pair of $D^-$ contains $u$ and
	$v$, so it is $uv\in D^+\cap D^-=\varnothing$, which is absurd; hence
	$|D|\geq4$. Assume $|D|=4$. If the two pairs of $D^+$ share a vertex,
	say $D^+=\{uv,uw\}$, then both pairs of $D^-$ contain $u$, and $v$, $w$
	lie in one of them each, so $D^-=D^+$, which is absurd. Hence
	$D^+=\{ab,xy\}$ with $a,b,x,y$ distinct, and $D^-$ is a perfect matching
	of $\{a,b,x,y\}$ other than $D^+$; exchanging $x$ and $y$ if necessary,
	$D^-=\{bx,ya\}$. Thus $D$ is an a$4$-cycle of $X$, and $Y=D(X)$ by
	\eqref{switch.sim}. Conversely, if $Y=\tau(X)$, then $D=\tau$ by
	\eqref{switch.sim}.

	(2). By \eqref{switch.sim},
	$E(\tau(X))\triangle E(\tau'(X))=\tau\triangle\tau'$, a set with
	$8-2|\tau\cap\tau'|$ elements, and $\tau(X)\neq\tau'(X)$. Apply (1).
\end{proof}

Finally, by a theorem of Barrus \cite[Theorem~6]{barrus2016realization},
the realization graph of a degree sequence is the Cartesian product of the
realization graphs of the degree sequences of the canonical components of
any of its realizations. The realizations of $(2^{(2)},1^{(2)})$ are the two
labeled paths with these degrees, which differ by a 2-switch, and the
realizations of $(2^{(4)})$ are the three labeled $4$-cycles, pairwise
related by 2-switches; hence $\mathcal{G}(P_4)\approx K_2$ and
$\mathcal{G}(C_4)\approx K_3$.

%=====================================================================
\section{Vertices at distance two}\label{sec_dos}

The main results of this article follow from the next theorem.

\begin{theorem}
	\label{intervalos}
	Let $X$ and $Z$ be two vertices at distance $2$ in a realization graph.
	Then the common neighbors of $X$ and $Z$ induce one of the six graphs
	\[
	2K_1,\quad 3K_1,\quad 4K_1,\quad P_3,\quad K_{1,3},\quad C_4 .
	\]
	Hence $X$, $Z$ and their common neighbors induce $K_{2,2}$, $K_{2,3}$,
	$K_{2,4}$, $K_{1,2,2}$, $K_{1,2,3}$ or $K_{2,2,2}$, respectively.
\end{theorem}

\begin{proof}
	Put $D=E(X)\triangle E(Z)$. In this proof, the edges and the non-edges are
	those of $X$. There are a 2-switch $\sigma$ on $X$ and a 2-switch
	$\theta$ on $\sigma(X)$ such that $Z=\theta\sigma(X)$; so
	$D=\sigma\triangle\theta$ by \eqref{switch.sim}. Since $X$ and $Z$ are
	neither equal nor adjacent, $|D|>4$ by \Cref{dif.sim}(1), and hence
	$|\sigma\cap\theta|\leq1$.

	If $\tau$ is an a$4$-cycle of $X$, then
	$E(\tau(X))\triangle E(Z)=\tau\triangle D$ by \eqref{switch.sim}. So, by
	\Cref{dif.sim}(1), the common neighbors of $X$ and $Z$ are the graphs
	$\tau(X)$ such that $|\tau\triangle D|=4$, that is, such that
	\begin{equation}
		\label{mitad}
		|\tau\cap D|=\tfrac12|D| .
	\end{equation}
	By \Cref{dif.sim}(2), two of them, $\tau(X)$ and $\tau'(X)$, are adjacent
	if and only if $|\tau\cap\tau'|=2$.

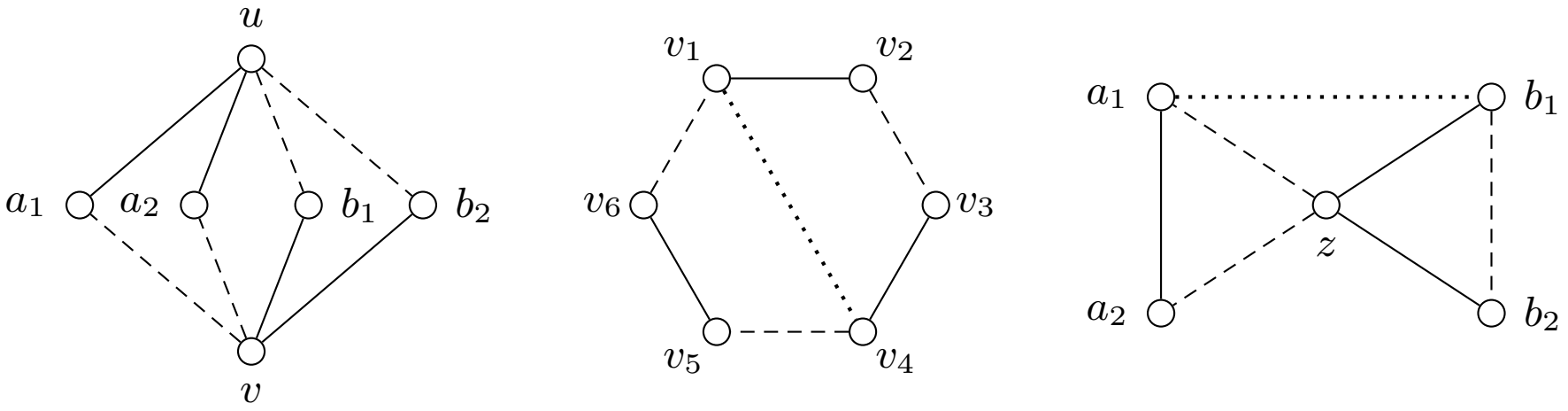
\begin{figure}[ht]
	\centering
	\begin{tikzpicture}[scale=0.95,baseline=0]
		\node[v,label={[lab]above:$u$}] (u) at (0,1.15) {};
		\node[v,label={[lab]below:$v$}] (w) at (0,-1.15) {};
		\node[v,label={[lab]left:$a_1$}] (a1) at (-1.35,0) {};
		\node[v,label={[lab]left:$a_2$}] (a2) at (-0.45,0) {};
		\node[v,label={[lab]right:$b_1$}] (b1) at (0.45,0) {};
		\node[v,label={[lab]right:$b_2$}] (b2) at (1.35,0) {};
		\draw (u)--(a1) (u)--(a2) (w)--(b1) (w)--(b2);
		\draw[non] (w)--(a1) (w)--(a2) (u)--(b1) (u)--(b2);
	\end{tikzpicture}
	\hfil
	\begin{tikzpicture}[scale=0.95,baseline=0]
		\foreach \i/\ang in {1/120,2/60,3/0,4/-60,5/-120,6/180}
		\node[v,label={[lab,inner sep=1pt]\ang:$v_{\i}$}] (\i) at (\ang:1.15) {};
		\draw (1)--(2) (3)--(4) (5)--(6);
		\draw[non] (2)--(3) (4)--(5) (6)--(1);
		\draw[dia] (1)--(4);
	\end{tikzpicture}
	\hfil
	\begin{tikzpicture}[scale=0.95,baseline=0]
		\node[v,label={[lab]below:$z$}] (z) at (0,0) {};
		\node[v,label={[lab]left:$a_1$}] (a1) at (-1.3,0.85) {};
		\node[v,label={[lab]left:$a_2$}] (a2) at (-1.3,-0.85) {};
		\node[v,label={[lab]right:$b_1$}] (b1) at (1.3,0.85) {};
		\node[v,label={[lab]right:$b_2$}] (b2) at (1.3,-0.85) {};
		\draw (a1)--(a2) (z)--(b1) (z)--(b2);
		\draw[non] (b1)--(b2) (z)--(a1) (z)--(a2);
		\draw[dia] (a1)--(b1);
	\end{tikzpicture}
	\caption{The set $D$ in the proof of \Cref{intervalos}: the pairs of $D$
		that are edges of $X$ are drawn solid, and those that are non-edges are
		drawn dashed. On the left, the situation at the end of Case~1; then the
		two possibilities of Case~2. The dotted pair $v_1v_4$ joins the ends of
		the complementary $3$-paths $v_1v_2v_3v_4$ and $v_1v_6v_5v_4$, and the
		dotted pair $a_1b_1$ joins the ends of $a_1a_2zb_1$ and $a_1zb_2b_1$.}
	\label{fig.D}
\end{figure}

	\medskip
	\emph{Case 1: $\sigma\cap\theta=\varnothing$.} Then $|D|=8$, and the
	a$4$-cycles that satisfy \eqref{mitad} are those contained in
	$D=\sigma\cup\theta$. Both $\sigma$ and $\theta$ are a$4$-cycles of $X$,
	because the pairs of $\theta$ have the same status in $X$ and in
	$\sigma(X)$. If there are no others contained in $D$, then the common
	neighbors of $X$ and $Z$ induce $2K_1$.

	Suppose that there is another one, $\tau$. By \Cref{dif.sim}(2), $\tau$
	has at most two pairs in $\sigma$ and at most two in $\theta$, so it has
	exactly two in each of them. The two pairs of $\tau\cap\sigma$ have a
	common vertex: otherwise the two pairs of $\tau\cap\theta$ would be
	disjoint too, and $\sigma$, $\tau$ and $\theta$ would have the same
	vertices, so that $\sigma$ and $\theta$ would share two pairs (see
	\Cref{sec_prelim}). Hence $\tau$ consists of a path of length $2$ contained
	in $\sigma$ and a path of length $2$ contained in $\theta$, with the same
	ends $u$ and $v$. So $u$ and $v$ are opposite vertices of $\sigma$ and of
	$\theta$, and $D$ consists of the eight pairs that join $u$ and $v$ to four
	other vertices. As the pairs of $\sigma$ and of $\theta$ are alternately
	edges and non-edges, these four vertices can be named $a_1,a_2,b_1,b_2$ so that $ua_i,vb_i$
	are edges and $va_i,ub_i$ are non-edges, for $i=1,2$. Hence the
	a$4$-cycles contained in $D$ are the four cycles $ua_ivb_ju$ with
	$i,j\in\{1,2\}$. Two of them share exactly two pairs if they have the
	same $i$ or the same $j$, and are disjoint otherwise. So the common
	neighbors of $X$ and $Z$ induce $C_4$.

	\medskip
	\emph{Case 2: $\sigma\cap\theta=\{uv\}$ for some pair $uv$.} Then
	$|D|=6$. Removing $uv$ from $\sigma$ and from $\theta$ we obtain two paths
	$uxyv$ and $ux'y'v$ without common pairs, whose union is $D$. So
	$x\neq x'$ and $y\neq y'$, and the equalities $x=y'$ and $y=x'$ do not
	hold simultaneously, since $xy\neq x'y'$. If none of them holds, $D$ is a
	$6$-cycle; if one of them holds, say $x=y'$, then $D$ consists of the triangles $xyvx$ and
	$xux'x$, whose only common vertex is $x$. Moreover, since $X$ and $Z$ have
	the same degrees, every vertex lies in as many edges as non-edges
	belonging to $D$. Hence, with suitable names for the vertices, one of the
	following holds (see \Cref{fig.D}):
	\begin{enumerate}[(1).]
		\item $D$ is a $6$-cycle $v_1v_2v_3v_4v_5v_6v_1$, whose pairs are
		alternately edges and non-edges;
		\item $D$ consists of two triangles $za_1a_2z$ and $zb_1b_2z$, where
		$a_1a_2,zb_1,zb_2$ are edges and $b_1b_2,za_1,za_2$ are non-edges.
	\end{enumerate}

	By a \emph{$3$-path} we mean a path of length $3$ contained in $D$. We
	need two facts about them.

	\emph{Fact 1. If $Q$ is a $3$-path, then $D-Q$ is a $3$-path with the same
	ends, and the pair joining these ends forms an a$4$-cycle with exactly one
	of $Q$ and $D-Q$.} In (1), the first assertion is clear. In (2), a
	$3$-path has pairs of both triangles, so it passes through $z$ and it is
	one of the paths
	\[
	a_ia_kzb_j\quad\text{and}\quad a_izb_lb_j,\qquad
	\text{where }\{i,k\}=\{j,l\}=\{1,2\}.
	\]
	For fixed $i$ and $j$, these two paths form a partition of $D$, and both
	join $a_i$ to $b_j$. In (1) as well as in (2), the pairs of one of the
	paths $Q$ and $D-Q$ are successively an edge, a non-edge and an edge, and
	those of the other one are a non-edge, an edge and a non-edge. The pair
	joining their ends forms an a$4$-cycle with the first one if it is a
	non-edge, and with the second one if it is an edge.

	\emph{Fact 2. There is a set $\mathcal{C}$ of $3$-paths that contains
	exactly one of $Q$ and $D-Q$ for every $3$-path $Q$, and such that any two
	of its elements have exactly one pair in common.} In (1), take the three
	$3$-paths whose middle pair is a non-edge. In (2), take the four paths
	$a_2a_1zb_1$, $a_1a_2zb_2$, $a_1zb_2b_1$ and $a_2zb_1b_2$.

	Now let $\tau$ be an a$4$-cycle that satisfies \eqref{mitad}, that is,
	$|\tau\cap D|=3$. It consists of a $3$-path and of the pair joining its
	ends. So, by Fact~1, the common neighbors of $X$ and $Z$ correspond to the
	elements of a set $\mathcal{P}$ that contains exactly one of $Q$ and
	$D-Q$ for every $3$-path $Q$. The pairs joining the ends of the $3$-paths,
	which are $v_iv_{i+3}$ in (1) and $a_ib_j$ in (2), are not in $D$, and they
	are different for different sets $\{Q,D-Q\}$; so two common neighbors of
	$X$ and $Z$ are adjacent if and only if the corresponding elements of $\mathcal{P}$ have exactly two pairs in common.

	Let $Q$ and $Q'$ be different elements of $\mathcal{C}$. As $|D|=6$,
	$|Q|=|Q'|=3$ and $|Q\cap Q'|=1$, we have $|(D-Q)\cap(D-Q')|=1$ and
	$|Q\cap(D-Q')|=2$. Therefore, two common neighbors of $X$ and $Z$ are
	adjacent if and only if exactly one of the corresponding elements of
	$\mathcal{P}$ belongs to $\mathcal{C}$. In other words, if $\mathcal{P}$
	has $m$ elements in $\mathcal{C}$ and $n$ elements outside $\mathcal{C}$,
	then the common neighbors of $X$ and $Z$ induce $K_{m,n}$, or $(m+n)K_1$
	if $m=0$ or $n=0$. Since $m+n=|\mathcal{C}|$ is $3$ in (1) and $4$ in (2),
	they induce $3K_1$ or $K_{1,2}=P_3$ in (1), and $4K_1$, $K_{1,3}$ or
	$K_{2,2}=C_4$ in (2).
\end{proof}

\begin{remark}
	\label{ocurren}
	The six graphs of \Cref{intervalos} do occur: $2K_1$, $P_3$ and $C_4$ in
	the realization graphs $C_4$, $K_{1,2,2}$ and $K_{2,2,2}$ (see
	\Cref{planar}); $3K_1$ in
	$\mathcal{G}(3^{(3)},1^{(3)})\approx K_{3,3}$
	\cite[Example~3]{barrus2016realization}; $K_{1,3}$ in
	$\mathcal{G}(2^{(3)},1^{(2)})\approx K_{1,3,3}$
	\cite[Figure~2]{barrus2023cliques}; and $4K_1$ in
	$\mathcal{G}(2^{(5)})$, which is $K_{6,6}$ minus a perfect matching
	\cite{fleischner1993generating}, \cite[Example~2]{barrus2016realization}.
\end{remark}

\begin{theorem}
	\label{C4.iff.complete}
	Let $\mathcal{G}(d)$ be a realization graph.
	\begin{enumerate}[1.]
		\item Two vertices at distance $2$ in $\mathcal{G}(d)$ are always
		opposite vertices of an induced $C_4$.
		\item Every vertex of $\mathcal{G}(d)$ that is not universal lies in an
		induced $C_4$.
		\item $\mathcal{G}(d)$ is complete if and only if it has no induced
		$C_4$.
	\end{enumerate}
\end{theorem}

\begin{proof}
	(1). None of the six graphs of \Cref{intervalos} is complete, so two
	vertices at distance $2$ have two non-adjacent common neighbors.

	(2). Since $\mathcal{G}(d)$ is connected, a vertex that is not universal
	has some vertex at distance $2$. Apply (1).

	(3). Complete graphs have no induced $C_4$, and a non-complete graph has a
	vertex that is not universal. Apply (2).
\end{proof}

In particular, a realization graph with at least three vertices has no cut
vertex, because two neighbors of a cut vertex that are separated by it would be
at distance $2$ and have only one common neighbor. This was announced by Barrus
\cite{barrus2019connectivity}, and it also follows from the fact that these
graphs have a Hamilton cycle \cite[Corollary~12.1]{baggett2026maximal}.

\begin{corollary}
	\label{split.iff.complete}
	For a realization graph $\mathcal{G}(d)$, the following are equivalent:
	$\mathcal{G}(d)$ is complete; $\mathcal{G}(d)$ is threshold;
	$\mathcal{G}(d)$ is split; $\mathcal{G}(d)$ is chordal. In particular,
	if $\mathcal{G}(d)$ is not complete, then it has an a$4$-cycle;
	equivalently, $\deg(\mathcal{G}(d))\geq1$.
\end{corollary}

\begin{proof}
	Complete graphs are threshold, threshold graphs are split, and split
	graphs are chordal \cite{foldes1977split}, that is, they have no induced
	cycle of length at least $4$. Hence the equivalences follow from
	\Cref{C4.iff.complete}. In particular, if $\mathcal{G}(d)$ is not
	complete, then it is not threshold, so a 2-switch can be performed on
	it (see \Cref{sec_prelim}).
\end{proof}

We remark that \Cref{C4.iff.complete} does not follow from the results on
the Hamiltonicity of realization graphs
\cite{hladik2026hamilton,baggett2026maximal}: the graph obtained from $K_5$ by
deleting an edge is Hamilton-connected and threshold, but it is not complete.

%=====================================================================
\section{Universal vertices and interchange graphs}\label{sec_universal}

\begin{proposition}
	\label{unique.universal}
	A non-complete realization graph has at most one universal vertex.
\end{proposition}

\begin{proof}
	Let $X$ and $Z$ be two non-adjacent vertices of a realization graph that
	has a universal vertex. Then $X$ and $Z$ are at distance $2$, and every
	universal vertex is a common neighbor of $X$ and $Z$ that is adjacent to
	all the other common neighbors. But each of the six graphs of
	\Cref{intervalos} has at most one universal vertex.
\end{proof}

\begin{corollary}
	\label{interchange}
	Let $G(R,S)$ be the interchange graph of the class of $(0,1)$-matrices
	with row sum vector $R$ and column sum vector $S$
	\cite{brualdi1980matrices}. Then $G(R,S)$ is complete if and only if it
	has no induced $C_4$, and hence if and only if it is split. If it is not
	complete, it has at most one universal vertex. In particular, a
	non-complete interchange graph of radius $1$ has exactly one central
	vertex.
\end{corollary}

\begin{proof}
	Let $R=(r_1,\dots,r_m)$ and $S=(s_1,\dots,s_n)$, and let $d$ be the
	sequence $(m-1+r_1,\dots,m-1+r_m,s_1,\dots,s_n)$. To each matrix
	$A=[a_{ij}]$ of the class we associate the realization $X_A$ of $d$ in
	which the vertices $K$ of the rows form a clique, the vertices $I$ of the
	columns form an independent set, and row $i$ is adjacent to column $j$ if
	and only if $a_{ij}=1$. If $Y$ is any realization of $d$, then
	$\sum_{v\in K}\deg_Y(v)-\sum_{v\in I}\deg_Y(v)=m(m-1)$, as in $X_A$;
	since $\sum_{v\in K}\deg_Y(v)\leq m(m-1)+e_Y(K,I)$ and
	$\sum_{v\in I}\deg_Y(v)\geq e_Y(K,I)$, where $e_Y(K,I)$ is the number of
	edges of $Y$ between $K$ and $I$, both inequalities are equalities, so
	$K$ is a clique and $I$ is independent in $Y$. Hence $A\mapsto X_A$ is a
	bijection onto the realizations of $d$, and since no 2-switch changes a
	pair inside $K$ or inside $I$, the 2-switches correspond exactly to the
	interchanges. Thus $G(R,S)\approx\mathcal{G}(d)$ (this observation goes
	back to \cite{arikati1999realization}), and the first assertions follow
	from
	\Cref{C4.iff.complete,split.iff.complete,unique.universal}. Finally, a
	graph with at least two vertices has radius $1$ exactly when it has a
	universal vertex, and in that case its central vertices are the universal
	ones.
\end{proof}

\begin{remark}
	\label{cono}
	Non-complete interchange graphs of radius $1$ are easy to find. For
	$r,s\geq2$, take $R=(s^{(r)},1)$ and $S=(r^{(s)},1)$. The matrices of this
	class are $M=\bigl(\begin{smallmatrix}J&0\\0&1\end{smallmatrix}\bigr)$,
	where $J$ is the $r\times s$ matrix of ones, and the $rs$ matrices
	$M_{ij}$, with $i\in[r]$ and $j\in[s]$, obtained from $M$ by the interchange
	on the rows $i,r+1$ and the columns $j,s+1$, because the positions of the only $1$ of the last row and
	of the only $1$ of the last column determine the matrix. Moreover,
	two of them, $M_{ij}$ and $M_{kl}$, differ by an interchange if and only if exactly one
	of the equalities $i=k$ and $j=l$ holds. So $G(R,S)$ is the graph obtained
	from $K_r\,\square\,K_s$ by adding a universal vertex. For $r=s=2$ this is
	Brualdi's example, and $G(R,S)\approx K_{1,2,2}$.
\end{remark}

%=====================================================================
\section{Planar realization graphs}\label{sec_planar}

\begin{theorem}
	\label{planar}
	Up to isomorphism, the planar realization graphs are the nine graphs
	\[
	K_1,\ \ K_2,\ \ K_3,\ \ K_4,\ \ C_4,\ \ K_{1,2,2},\ \ K_{2,2,2},\ \
	K_2\,\square\,K_3,\ \ K_2^{\square3},
	\]
	and the outerplanar ones are $K_1$, $K_2$, $K_3$ and $C_4$.
\end{theorem}

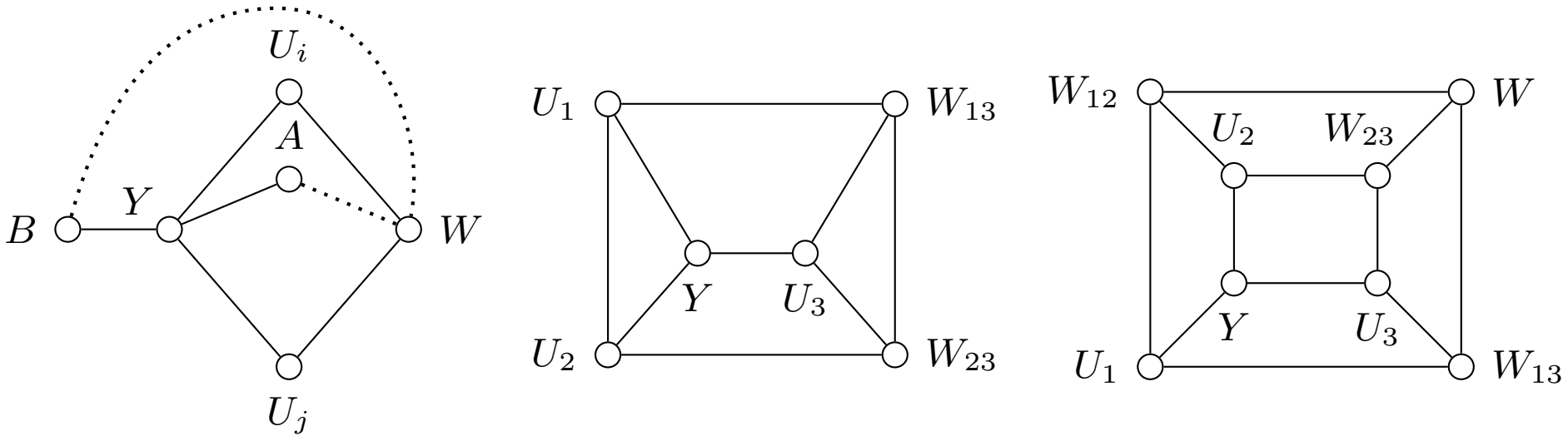
\begin{figure}[ht]
	\centering
	\begin{tikzpicture}[scale=0.95,baseline=0]
		\node[v,label={[lab,inner sep=1pt]above left:$Y$}] (Y) at (-0.9,0) {};
		\node[v,label={[lab]right:$W$}] (W) at (1.1,0) {};
		\node[v,label={[lab]above:$U_i$}] (Ui) at (0.1,1.15) {};
		\node[v,label={[lab]below:$U_j$}] (Uj) at (0.1,-1.15) {};
		\node[v,label={[lab]above:$A$}] (A) at (0.1,0.42) {};
		\node[v,label={[lab]left:$B$}] (B) at (-1.75,0) {};
		\draw (Y)--(Ui)--(W)--(Uj)--(Y);
		\draw (Y)--(A) (Y)--(B);
		\draw[dia] (A)--(W);
		\draw[dia] (B) to[out=75,in=180] (0,1.85) to[out=0,in=80] (W);
	\end{tikzpicture}
	\hfil
	\begin{tikzpicture}[scale=0.95,baseline=0]
		\node[v,label={[lab]below:$Y$}] (Y) at (-0.45,-0.2) {};
		\node[v,label={[lab]left:$U_1$}] (U1) at (-1.2,1.05) {};
		\node[v,label={[lab]left:$U_2$}] (U2) at (-1.2,-1.05) {};
		\node[v,label={[lab]below:$U_3$}] (U3) at (0.45,-0.2) {};
		\node[v,label={[lab]right:$W_{13}$}] (W13) at (1.2,1.05) {};
		\node[v,label={[lab]right:$W_{23}$}] (W23) at (1.2,-1.05) {};
		\draw (Y)--(U1)--(U2)--(Y) (U3)--(W13)--(W23)--(U3);
		\draw (Y)--(U3) (U1)--(W13) (U2)--(W23);
	\end{tikzpicture}
	\hfil
	\begin{tikzpicture}[scale=0.95,baseline=0]
		\node[v,label={[lab]below:$Y$}] (Y) at (-0.6,-0.45) {};
		\node[v,label={[lab]left:$U_1$}] (U1) at (-1.3,-1.15) {};
		\node[v,label={[lab]above:$U_2$}] (U2) at (-0.6,0.45) {};
		\node[v,label={[lab]below:$U_3$}] (U3) at (0.6,-0.45) {};
		\node[v,label={[lab]left:$W_{12}$}] (W12) at (-1.3,1.15) {};
		\node[v,label={[lab]right:$W_{13}$}] (W13) at (1.3,-1.15) {};
		\node[v,label={[lab,xshift=-4pt]above:$W_{23}$}] (W23) at (0.6,0.45) {};
		\node[v,label={[lab]right:$W$}] (W) at (1.3,1.15) {};
		\draw (Y)--(U2)--(W23)--(U3)--(Y);
		\draw (U1)--(W12)--(W)--(W13)--(U1);
		\draw (Y)--(U1) (U2)--(W12) (U3)--(W13) (W23)--(W);
	\end{tikzpicture}
	\caption{The proof of \Cref{planar}: the cycle $YU_iWU_jY$ of Step~1, where
		the dotted edges are the ones that we deduce, and the graphs
		$K_2\,\square\,K_3$ and $K_2^{\square3}$ as they appear in Step~5.}
	\label{fig.planar}
\end{figure}

\begin{proof}
	\emph{The nine graphs are realization graphs.} We have
	$K_1\approx\mathcal{G}(0)$, $K_2\approx\mathcal{G}(P_4)$,
	$K_3\approx\mathcal{G}(C_4)$ and $K_4\approx\mathcal{G}(4,2,1^{(4)})$
	\cite[Theorem~4.4]{barrus2023cliques}, and $K_{1,2,2}$ appears in
	\Cref{cono}. A realization of $(2,1^{(4)})$ is determined by the two
	neighbors of its vertex of degree $2$, and two realizations are adjacent
	unless these sets of neighbors are disjoint; so
	$K_{2,2,2}\approx\mathcal{G}(2,1^{(4)})$. By
	\cite[Theorem~6]{barrus2016realization}, $C_4\approx K_2\,\square\,K_2$,
	$K_2\,\square\,K_3$ and $K_2^{\square3}$ are the realization graphs of
	$P_4\circ P_4$, $P_4\circ C_4$ and $P_4\circ P_4\circ P_4$. All these
	graphs are planar. Moreover, $K_1$, $K_2$, $K_3$ and $C_4$ are outerplanar,
	and the other five are not, because an outerplanar graph has a vertex of
	degree at most $2$.

	\medskip
	\emph{There are no others.} Let $\mathcal{G}$ be a planar realization
	graph. If $\mathcal{G}$ is complete, it has at most four vertices. Assume
	that $\mathcal{G}$ is not complete, and fix an embedding of $\mathcal{G}$
	in the plane. By \Cref{intervalos},
	\begin{equation}
		\label{dos.a.cuatro}
		\parbox{0.8\textwidth}{two vertices at distance $2$ in $\mathcal{G}$
			have two non-adjacent common neighbors, and at most four common
			neighbors in total.}
	\end{equation}
	We shall use the planarity of $\mathcal{G}$ in the following way. Let $C$
	be a cycle of $\mathcal{G}$ through a vertex $Y$, and let $A$ and $B$ be
	neighbors of $Y$ outside $C$ such that the edges $YA$ and $YB$ leave $Y$ on
	different sides of $C$. Then $A$ and $B$ lie on different sides of $C$, so
	they are at distance $2$ and
	\begin{equation}
		\label{separa}
		\text{all the common neighbors of $A$ and $B$ belong to $C$.}
	\end{equation}

	\emph{Step 1: every vertex of $\mathcal{G}$ has degree at most $4$.} Let
	$U_1,\dots,U_k$ be the neighbors of a vertex $Y$, in their cyclic order
	around $Y$, and let $k\geq4$. Then
	\begin{equation}
		\label{no.consecutivos}
		\text{non-consecutive neighbors of $Y$ are not adjacent.}
	\end{equation}
	Indeed, if $U_i$ and $U_j$ were non-consecutive and adjacent, there would
	be neighbors $A$ and $B$ of $Y$ on different sides of the triangle
	$YU_iU_jY$, and their common neighbors would be pairwise adjacent by
	\eqref{separa}, against \eqref{dos.a.cuatro}.

	Suppose that $k\geq5$, and let $U_i$ and $U_j$ be non-consecutive. By
	\eqref{no.consecutivos}, they are at distance $2$, and a common neighbor of
	them that is adjacent to $Y$ must be consecutive to both; there is at most
	one such vertex, because $k\geq5$. Since, by \eqref{dos.a.cuatro}, $U_i$ and
	$U_j$ have two non-adjacent common neighbors, at least one of these, say
	$W$, is neither $Y$ nor adjacent to $Y$. Now consider the cycle
	$C=YU_iWU_jY$ (see \Cref{fig.planar}, left), and let $A$ and $B$ be any neighbors of $Y$ on
	different sides of $C$. By \eqref{dos.a.cuatro} and \eqref{separa}, $C$
	contains two non-adjacent common neighbors of $A$ and $B$, which are either
	$U_i$ and $U_j$, or $Y$ and $W$. In the first case, by
	\eqref{no.consecutivos}, both $A$ and $B$ would be consecutive to $U_i$ and
	to $U_j$, and $k$ would be $4$. So $W$ is adjacent to $A$ and to $B$. Since
	both sides of $C$ contain neighbors of $Y$, we conclude that $W$ is
	adjacent to all the neighbors of $Y$. Then $Y$ and $W$ have $k\geq5$ common
	neighbors, against \eqref{dos.a.cuatro}.

	\emph{Step 2: the common neighbors of two vertices $X$ and $Z$ at distance
	$2$ induce $2K_1$, $P_3$ or $C_4$.} We have to rule out the other three
	graphs of \Cref{intervalos}, and we use the notation of its proof. If the
	common neighbors of $X$ and $Z$ induced $K_{1,3}$, then $\mathcal{G}$ would
	contain $K_{1,2,3}$, and hence $K_{3,3}$, which is not planar.

	If they induced $3K_1$, then $D$ would be the $6$-cycle of (1), and the
	elements of $\mathcal{P}$ would be all in $\mathcal{C}$ or all outside
	$\mathcal{C}$; that is, by Fact~1, the pairs $v_1v_4,v_2v_5,v_3v_6$ would
	have the same status. Then, among the nine pairs that join
	$\{v_1,v_3,v_5\}$ to $\{v_2,v_4,v_6\}$, there would be three pairwise disjoint ones with one
	status and six with the other. Replacing these three pairs by any three
	pairwise disjoint pairs among the nine, we would obtain six vertices of
	$\mathcal{G}$, two of them being adjacent if and only if the corresponding
	triples share exactly one pair. If we regard the triples as permutations of
	three elements, this means that the permutations have different parity. So
	the six vertices induce $K_{3,3}$, which is not planar.

	If they induced $4K_1$, then $D$ would consist of the two triangles of
	(2), and again the elements of $\mathcal{P}$ would be all in $\mathcal{C}$
	or all outside $\mathcal{C}$; that is, by Fact~1, $a_1b_1$ and $a_2b_2$
	would have one status, and $a_1b_2$ and $a_2b_1$ the other one. Then the
	vertices of $D$ would induce the $5$-cycle $zb_1a_1a_2b_2z$ or the $5$-cycle
	$zb_1a_2a_1b_2z$ in $X$. As $C_5$ has five a$4$-cycles, the degree of $X$
	in $\mathcal{G}$ would be at least $5$, against Step~1.

	\emph{Step 3: if the common neighbors of some $X$ and $Z$ at distance $2$
	induce $C_4$, then $\mathcal{G}\approx K_{2,2,2}$.} Indeed, $\mathcal{G}$
	contains $K_{2,2,2}$, all of whose vertices have degree $4$. By Step~1,
	and since $\mathcal{G}$ is connected, there are no more vertices.

	\emph{Step 4: if Step~3 does not apply, and the common neighbors of some
	$X$ and $Z$ at distance $2$ induce $P_3$, then
	$\mathcal{G}\approx K_{1,2,2}$.} Let $AOB$ be the path induced by the common
	neighbors of $X$ and $Z$. By Step~1, $X,Z,A,B$ are all the neighbors of
	$O$, and the only non-adjacent pairs among them are $XZ$ and $AB$. If
	$\mathcal{G}$ had more than these five vertices, some other vertex $W$
	would be adjacent to one of $X,Z,A,B$, and it would be at distance $2$ from
	$O$. By \eqref{dos.a.cuatro}, $W$ would be adjacent to $X$ and $Z$, or to
	$A$ and $B$. The former is impossible, because the common neighbors of $X$
	and $Z$ are $A,O,B$. In the latter case, $A$ and $B$ would have the four
	common neighbors $X,Z,O,W$, and Step~3 would apply by Step~2.

	\emph{Step 5: in the remaining case, $\mathcal{G}$ is $C_4$,
	$K_2\,\square\,K_3$ or $K_2^{\square3}$.} Now the common neighbors of two
	vertices at distance $2$ always induce $2K_1$, that is,
	\begin{equation}
		\label{exactamente.dos}
		\parbox{0.8\textwidth}{two vertices at distance $2$ in $\mathcal{G}$
			have exactly two common neighbors, which are not adjacent.}
	\end{equation}

	Every vertex $Y$ has two non-adjacent neighbors: this follows from
	\eqref{exactamente.dos} if there is a vertex at distance $2$ from $Y$, and
	otherwise $Y$ is universal and $\mathcal{G}$ is not complete. We claim that
	$Y$ has at most three neighbors. Otherwise, by Step~1, it has four,
	$U_1,U_2,U_3,U_4$, in this cyclic order. By \eqref{no.consecutivos} and
	\eqref{exactamente.dos}, $U_1$ and $U_3$ have a common neighbor $W\neq Y$,
	which is not adjacent to $Y$. By \eqref{separa}, applied to the cycle
	$YU_1WU_3Y$, the two common neighbors of $U_2$ and $U_4$ belong to this
	cycle; one of them is $Y$ and the other one is not adjacent to $Y$, so it
	is $W$. Then $Y$ and $W$ have four common neighbors, against
	\eqref{exactamente.dos}. This proves the claim.

	Thus every vertex has degree $2$ or $3$. If all the degrees are $2$, then
	$\mathcal{G}$ is a cycle, and it is $C_4$ by \eqref{exactamente.dos}.
	Otherwise, let $Y$ be a vertex of degree $3$, with neighbors
	$U_1,U_2,U_3$. For non-adjacent $U_i$ and $U_j$, let $W_{ij}$ be their
	common neighbor other than $Y$. By \eqref{exactamente.dos}, $W_{ij}$ is not
	adjacent to $Y$, and $U_i$ and $U_j$ are the only common neighbors of $Y$
	and $W_{ij}$; so the vertices $W_{ij}$ are pairwise different.

	Suppose first that $\mathcal{G}$ has a triangle. Its vertices have two
	non-adjacent neighbors, so they have degree $3$, and we may assume that the
	triangle is $YU_1U_2Y$. If $U_3$ were adjacent to exactly one of $U_1$ and
	$U_2$, say to $U_1$, then $U_2$ and $U_3$ would have the adjacent common
	neighbors $Y$ and $U_1$, against \eqref{exactamente.dos}; and if it were
	adjacent to both, then $\mathcal{G}$ would be $K_4$. So $U_3$ is adjacent
	to neither, and we have $N_{U_1}=\{Y,U_2,W_{13}\}$,
	$N_{U_2}=\{Y,U_1,W_{23}\}$ and $N_{U_3}=\{Y,W_{13},W_{23}\}$. Now
	$W_{13}$ and $U_2$ are not adjacent, and they have the common neighbor
	$U_1$; so they have another one in $N_{U_2}$, which is not $Y$, because
	$W_{13}$ is not adjacent to $Y$. Hence $W_{13}$ and $W_{23}$ are adjacent.
	All these six vertices have degree $3$, so there are no more, and
	$\mathcal{G}\approx K_2\,\square\,K_3$ (see \Cref{fig.planar}, center).

	Suppose finally that $\mathcal{G}$ has no triangles. Then
	$N_{U_1}=\{Y,W_{12},W_{13}\}$, $N_{U_2}=\{Y,W_{12},W_{23}\}$ and
	$N_{U_3}=\{Y,W_{13},W_{23}\}$. The vertices $W_{12},W_{13},W_{23}$ are
	pairwise non-adjacent, since any two of them have a common neighbor. So
	$W_{12}$ and $W_{13}$ have a common neighbor $W$ other than $U_1$. It is a
	new vertex, because none of $Y,U_2,U_3,W_{23}$ is adjacent to both $W_{12}$
	and $W_{13}$. Hence $N_{W_{12}}=\{U_1,U_2,W\}$. Also
	$W_{12}$ and $W_{23}$ have a common neighbor other than $U_2$, and it is
	$W$, because $U_1$ is not adjacent to $W_{23}$. So $W$ is adjacent to
	$W_{12}$, $W_{13}$ and $W_{23}$. All these eight vertices have degree $3$, so
	there are no more, and $\mathcal{G}\approx K_2^{\square3}$ (see
	\Cref{fig.planar}, right).
\end{proof}

%=====================================================================
\section{Concluding remarks and open questions}\label{sec_open}

\emph{Perfect realization graphs.} Barrus \cite{barrus2016realization} also
mentioned perfect graphs. The bipartite realization graphs, which are
described in \cite[Theorem~9]{barrus2016realization}, are perfect, and so
are the graphs of \Cref{cono}: $K_r\,\square\,K_s$ is the line graph of
$K_{r,s}$, so it is perfect, and adding a universal vertex preserves
perfection. On the other hand, induced pentagons are common: for instance,
the perfect matchings
\[
\{12,34,56\},\ \{14,23,56\},\ \{14,26,35\},\ \{16,24,35\},\ \{16,25,34\}
\]
induce $C_5$ in $\mathcal{G}(1^{(6)})$, where two perfect matchings are
adjacent if and only if they share exactly one pair. A computer search shows
that, for the degree sequences of length at most $8$, a realization graph is
perfect if and only if it has no induced $C_5$. This is not true in general.
Consider the graph $K_3\,\square\,K_2\,\square\,K_2$, which is the
realization graph of $P_4\circ P_4\circ C_4$ by
\cite[Theorem~6]{barrus2016realization}. Two consecutive edges of an induced
$C_5$ in it would change different coordinates, since otherwise they would lie
in a triangle; so each coordinate would change at most twice along the cycle.
But a coordinate that changes does it at least twice, and $5$ is odd. So there
is no induced $C_5$. However, writing the vertices as words,
\[
000,\ 100,\ 110,\ 210,\ 211,\ 011,\ 001
\]
induce $C_7$, so this graph is not perfect.

Let us see that the question reduces to prime degree sequences. By
\cite[Theorem~6]{barrus2016realization}, if $\mathcal{G}(d)$ is neither $K_1$
nor the realization graph of a prime degree sequence, then
$\mathcal{G}(d)\approx A\,\square\,B$, where $A$ and $B$ are realization
graphs with at least two vertices. Suppose that it is not bipartite. Then one of the factors, say $A$, has a triangle
\cite[Theorem~9]{barrus2016realization}. If $B$ is not complete, then
$K_3\,\square\,C_4\prec\mathcal{G}(d)$ by \Cref{C4.iff.complete}, and
$\mathcal{G}(d)$ is not perfect, because
$K_3\,\square\,C_4\approx K_3\,\square\,K_2\,\square\,K_2$. So, if
$\mathcal{G}(d)$ is perfect, then $B$ is complete and, by symmetry, $A$ is
complete too when $B$ has a triangle. Hence $\mathcal{G}(d)$ is
$K_r\,\square\,K_s$, which is always perfect, or $A\,\square\,K_2$; and $A\,\square\,K_2$ is perfect if and only if $A$ is a
\emph{parity graph} \cite{jansen1998parity}, that is, any two induced paths of
$A$ with the same ends have lengths of the same parity.

\begin{question}
	\label{q.perfect}
	Let $d$ be a prime degree sequence. Is $\mathcal{G}(d)$ perfect if and
	only if it has no induced $C_5$? Which prime degree sequences have perfect
	realization graphs?
\end{question}

\emph{Interchange graphs.} \Cref{interchange} describes the center of a
non-complete interchange graph of radius $1$. It would be interesting to
describe the centers of interchange graphs, and of realization graphs, of
radius $2$, in the spirit of Brualdi's problem
\cite[p.~176]{brualdi1980matrices}.

\emph{Iterated realization graphs.} Since $\mathcal{G}(d)$ is itself a
graph, the construction can be iterated. By \Cref{split.iff.complete} and
\eqref{G(X)=K1}, the realization graph of $\mathcal{G}(d)$ is a single vertex
if and only if $\mathcal{G}(d)$ is complete. The behavior of the iterates in
general deserves further study.

%%%%%%%%%%%%%%%%%%%%%%%%%%%%%%%%%%%%%%%%%%%%%%%%%%%%%%%%%%%%%%%%%%%%%%%%


\begin{thebibliography}{99}

	\bibitem{arikati1999realization}
	S.~R. Arikati and U.~N. Peled.
	\newblock The realization graph of a degree sequence with majorization
	gap 1 is Hamiltonian.
	\newblock {\em Linear Algebra and its Applications}, 290:213--235, 1999.

	\bibitem{baggett2026maximal}
	J.~S. Baggett.
	\newblock Maximal Hamiltonicity of realization graphs of degree sequences.
	\newblock {\em arXiv preprint arXiv:2609.08007}, 2026.

	\bibitem{baggett2026interchange}
	J.~S. Baggett and H.~Yan.
	\newblock Interchange graphs of $(0,1)$-matrices are maximally
	Hamiltonian.
	\newblock {\em arXiv preprint arXiv:2607.13165}, 2026.

	\bibitem{barrus2016realization}
	M.~D. Barrus.
	\newblock On realization graphs of degree sequences.
	\newblock {\em Discrete Mathematics}, 339(8):2146--2152, 2016.

	\bibitem{barrus2019connectivity}
	M.~D. Barrus.
	\newblock Connectivity in realization graphs.
	\newblock Abstract of a talk, 2019.
	\url{https://www.math.fau.edu/combinatorics2019/barrus19.pdf}.

	\bibitem{barrus2023cliques}
	M.~D. Barrus and N.~Haronian.
	\newblock Cliques in realization graphs.
	\newblock {\em Discrete Mathematics}, 346(1):113184, 2023.

	\bibitem{brualdi1980matrices}
	R.~A. Brualdi.
	\newblock Matrices of zeros and ones with fixed row and column sum
	vectors.
	\newblock {\em Linear Algebra and its Applications}, 33:159--231, 1980.

	\bibitem{brualdi2006combinatorial}
	R.~A. Brualdi.
	\newblock {\em Combinatorial Matrix Classes}, volume 108 of {\em
		Encyclopedia of Mathematics and its Applications}.
	\newblock Cambridge University Press, 2006.

	\bibitem{chartrand2010graphs}
	G.~Chartrand, L.~Lesniak, and P.~Zhang.
	\newblock {\em Graphs \& Digraphs}.
	\newblock Textbooks in Mathematics. CRC Press, 5th edition, 2010.

	\bibitem{chvatal1977aggregation}
	V.~Chv{\'a}tal and P.~L. Hammer.
	\newblock Aggregation of inequalities in integer programming.
	\newblock In {\em Studies in Integer Programming}, volume~1 of {\em Annals of
		Discrete Mathematics}, pages 145--162. North-Holland, 1977.

	\bibitem{fleischner1993generating}
	H.~Fleischner, P.~Hor\'ak, and J.~\v{S}ir\'a\v{n}.
	\newblock Generating Hamiltonian cycles in complete graphs.
	\newblock {\em Acta Mathematica Universitatis Comenianae (N.S.)},
	62(2):155--159, 1993.

	\bibitem{foldes1977split}
	S.~F{\"o}ldes and P.~L. Hammer.
	\newblock Split graphs.
	\newblock In {\em Proceedings of the Eighth Southeastern Conference on
		Combinatorics, Graph Theory and Computing}, Congressus Numerantium
		XIX, pages 311--315. Utilitas Mathematica, 1977.

	\bibitem{fulkerson1965}
	D.~R. Fulkerson, A.~J. Hoffman, and M.~H. McAndrew.
	\newblock Some properties of graphs with multiple edges.
	\newblock {\em Canadian Journal of Mathematics}, 17:166--177, 1965.

	\bibitem{hladik2026hamilton}
	P.~Hladík and J.~Fink.
	\newblock The realization graph of every degree sequence has a Hamilton
	path.
	\newblock {\em arXiv preprint arXiv:2607.18146}, 2026.

	\bibitem{jansen1998parity}
	K.~Jansen.
	\newblock A new characterization for parity graphs and a coloring problem
	with costs.
	\newblock In {\em LATIN'98: Theoretical Informatics}, volume 1380 of {\em
		Lecture Notes in Computer Science}, pages 249--260. Springer, 1998.

	\bibitem{mahadev1995threshold}
	N.~V.~R. Mahadev and U.~N. Peled.
	\newblock {\em Threshold Graphs and Related Topics}, volume~56 of {\em Annals of
		Discrete Mathematics}.
	\newblock Elsevier, 1995.

	\bibitem{maurer1973matroid}
	S.~B. Maurer.
	\newblock Matroid basis graphs. {I}.
	\newblock {\em Journal of Combinatorial Theory, Series B},
	14(3):216--240, 1973.

	\bibitem{pastine20252}
	V.~N. Schv{\"o}llner and A.~Pastine.
	\newblock The 2-switch-degree of a graph.
	\newblock {\em arXiv preprint arXiv:2511.23327}, 2025.

	\bibitem{schvollner2026classification}
	V.~N. Schv{\"o}llner.
	\newblock Classification of prime graphs with 2-switch-degree at most 4.
	\newblock {\em arXiv preprint arXiv:2609.40274}, 2026.

	\bibitem{tyshkevich2000decomposition}
	R.~Tyshkevich.
	\newblock Decomposition of graphical sequences and unigraphs.
	\newblock {\em Discrete Mathematics}, 220:201--238, 2000.

\end{thebibliography}
\end{document}